\documentclass[11pt]{amsart}
\usepackage{graphicx} 
\usepackage{longtable}
\usepackage[table]{xcolor}
\usepackage{booktabs}
\usepackage{amsmath}
\usepackage{amssymb}
\usepackage{mathdots}
\usepackage{xcolor}
\usepackage{comment}
\newtheorem{thm}{Theorem}
\newtheorem{prop}{Proposition}
\newtheorem{cor}{Corollary}
\newtheorem{conj}{Conjecture}
\newtheorem{lem}{Lemma}
\newtheorem{rem}{Remark}
\newtheorem{ex}{Example}

\newcommand{\R}{{\mathbb R}}
\newcommand{\Q}{{\mathbb Q}}
\newcommand{\Z}{{\mathbb Z}}
\newcommand{\C}{{\mathbb C}}
\newcommand{\N}{{\mathbb N}}

\renewcommand{\Re}{{\mathrm{Re}}}

\author[S. Akiyama]{Shigeki Akiyama}
\address[S. Akiyama]{Institute of Mathematics, University of Tsukuba, 1-1-1 Tennodai, Tsukuba, Ibaraki, 305-8571 Japan}
\email{akiyama@math.tsukuba.ac.jp}
\author[H. Hichri]{Hachem Hichri}
\address[H. Hichri]{Institut pr\'eparatoire aux \'etudes d'ing\'enieurs de Monastir, Universit\'e de  Monastir, Monastir Tunisia}
\email{hachem.hichri@ipeim.rnu.tn}

\title{Beta expansion in Pisot power basis}

\date{}
\begin{document}

\begin{abstract}
Rational numbers have eventually periodic expansions
by beta expansion
in 
the Pisot number $\beta$ basis. 
In this paper, we show an unexpected 
boundedness property of the period 
when we raise the basis to powers, i.e., $\beta^n$ for $n=1,2,\dots$. 
We also observe that the sequence of periods 
with respect to 
the basis $\beta^n$ becomes eventually periodic or not, 
depending on the Pisot number $\beta$. 
We give a complete 
description of this phenomenon. In the non periodic case,
the sequence is related to Rote sequence generated by  
the coding of irrational rotation.
\end{abstract}

\date{}
\maketitle
\section{Introduction}

The \(\beta\)-transformation, introduced by R\'enyi~\cite{Renyi57} and studied by Parry~\cite{Parry60},  provides a natural dynamical framework for representing real numbers in non-integer bases. For a real number  \(\beta>1\), it is defined on \([0,1)\) by
\[
T_\beta(x)=\beta x-\lfloor\beta x\rfloor.
\]
Iterating this map yields the greedy \(\beta\)-expansion of \(x\in[0,1)\): setting
\[
x_n=\lfloor\beta T_\beta^{n-1}(x)\rfloor,
\qquad n\geq 1,
\]
we obtain
\[
x=\sum_{n\geq1}\frac{x_n}{\beta^n}.
\]
 see, for instance, \cite{FrougnySakarovitch10}.
The digit sequence
$
d_\beta(x)=x_1x_2\cdots
$
takes its values in the alphabet
$
\mathcal A=\mathcal A_\beta=\{0,1,\ldots,\lceil\beta\rceil-1\}.
$

Many dynamical properties of a
piecewise
expanding dynamical system is well described
by the orbit of the discontinuity, in our case, the right end point \(1\). 
More precisely, the expansion of \(1\) is defined by the left limit
\[
d_\beta(1)
:=\lim_{\varepsilon\downarrow0}
d_\beta(1-\varepsilon)
=c_1c_2\cdots.
\]
where the limit is taken in the product topology on $\mathcal A^{\mathbb N}$.
Let $\sigma\bigl((x_i)\bigr):=(x_{i+1})$ denote the left shift and let $\prec_{\mathrm{lex}}$ (resp.\ $\preceq_{\mathrm{lex}}$) denote the
strict (resp.\ non-strict) lexicographic order. Following characterizations
are due to Parry~\cite{Parry60}; we refer to \textit{\textbf{Parry's criterion}}:
Let $\beta>1$ and $d_\beta(1)=a_1a_2\cdots$.
\begin{enumerate}
\item A word $x_1x_2\cdots\in\mathcal A^{\mathbb N}$ equals $d_\beta(x)$ for some
      $x\in[0,1)$ if and only if
      $$
      \sigma^n(x_1x_2\cdots)\prec_{\mathrm{lex}}a_1a_2\cdots\qquad\text{for all } n\ge0 .$$
     
\item Let $a=(a_i)_{i\ge 1}$ be a sequence of nonnegative integers with
$a_1\ge 1$ and $a_i\le a_1$ for $i\ge 2$, and which is different from
$10^{\omega}$. Then there exists a unique real number $\beta>0$ such that
\[
  \sum_{i\ge 1} a_i\,\beta^{-i}=1 .
\]
Furthermore, $(a_i)_{i\ge 1}$ is the $\beta$-expansion of $1$ if and only if
$$\sigma^{n}(a)\preceq_{\mathrm{lex}} a$$ for every $n\ge 1$ (c.f. \cite{Fr02}).
\end{enumerate}

We say that $x_1x_2\cdots\in\mathcal A^{\mathbb N}$ is \emph{admissible} if condition 
(1) holds, and that a finite word $x_1\cdots x_n\in\mathcal A^{*}$ is
admissible if $x_1\cdots x_n0^{\infty}$ is admissible.

The periodicity of the expansion of one 
is equivalent to the finiteness of the corresponding orbit of $1-0$
under $T_\beta$. When this happens, $\beta$ 
is called a {\it Parry number}.
A real number $\beta>1$ is a 
\emph{Pisot number} 
if it is an algebraic integer of degree $d$ whose other conjugates
$\beta_2,\dots,\beta_d$ all lie in the open unit disc (see~\cite{BDGPS92}).
Bertrand~\cite{Ber79} and Schmidt~\cite{Schmidt80} independently proved:
\begin{quote}
  \emph{if $\beta$ is a Pisot number, then every $y\in\Q(\beta)\cap[0,1)$,
  has an eventually
  periodic expansion}
  \[
    d_\beta(x)=a_1\cdots a_m\,(a_{m+1}\cdots a_{m+\ell})^{\infty}.
  \]
\end{quote}
We denote by $D_0(y,\beta):=m$ and $D_1(y,\beta):=\ell$ the minimal
\emph{preperiod} and \emph{period}, and write $D=D_0+D_1$ for the total length.
In particular, Pisot number is a Parry number, see \cite{Blanchard89}.

Frougny--Solomyak~\cite{FrougnySolomyak92} studied the finiteness property,
that the orbits of all elements in $y\in \Z[\beta]\cap [0,1)$ is finite.
This property is related to the natural extension of $\beta$-transformation.
See Akiyama~\cite{Akiyama98} and Frougny--Sakarovitch~\cite{FrougnySakarovitch10}
for surveys, and Ito--Rao~\cite{ItoRao05},
Akiyama--Barat--Berth\'e--Siegel~\cite{ABBS08} and
Berth\'e--Siegel~\cite{BertheSiegel07} for \emph{purely} periodic expansions.


If $\beta$ is a Pisot number,
then it is easy to see that  $\beta^n$ is also Pisot number 
for every $n\ge1$ of the
same degree. 
\cite{Ber79, Schmidt80} implies that
each $D_i(y,\beta^n)$ for $y\in \Z[\beta]\cap [0,1)$
is finite. We wish to know how does it depend on $n$. 
As the base $\beta^n$ grows exponentially and the digits
belong to the alphabet
$\{0,\ldots,\lceil\beta^n\rceil-1\}$, 
one might expect that the preperiod and period of the
$\beta^n$-expansion of $y$ to grow rapidly with
$n$. 
However, numerical experiments with a lot of Pisot
numbers show the contrary,
the preperiods and
periods seemingly remain remarkably small when $n$ takes large values. These lead us to  propose what follows:
\begin{conj}
\label{UB}
Let $\beta$ be a Pisot number of degree $d$ and $q\in \N$.
There exist 
a constant $C(d,q)$ and a positive
 integer $n_0=n_0(\beta,q)$
such that 
for any 
$y\in \frac 1q \Z[\beta]\cap [0,1]$, 
the period of the expansion of $y$ in base $\beta^n\ (n\ge n_0)$
is not greater than $C(d,q)$.
\end{conj}

Indeed, one can prove this for quadratic Pisot numbers 
in Corollary \ref{Bound} but it is not clear for a
Pisot number of degree $d\ge 3$, see Theorem \ref{Quad}.
Hereafter we restrict our scope to
the case when $y$ is {\bf rational} and obtain affirmative 
partial results towards this conjecture. 
Interestingly, we can derive 
precise description of the period and preperiod for a rational
$y=p/q$ when $q$ and the norm of $\beta$ is coprime. 
Hereafter, in the introduction, 
we illustrate our results by examples.

Table~\ref{tab1}
presents two cubic Pisot numbers whose minimal polynomials 
are 
$x^3=2x^2+x+2$ and  
$x^3=2x^2+x-1$. Here we display the
pairs $(D_0,D_1)$, representing the preperiod and period,
respectively, of the $\beta^n$-expansions of $1$ and $1/3$, for
$21\leq n\leq32$.
\begin{table}[ht]
\centering\small
\setlength{\tabcolsep}{4pt}
\begin{minipage}[t]{0.49\textwidth}
\centering
\textbf{Example 3} ($x^3=2x^2+x-1$)\\[2pt]
\begin{tabular}{r|c|c}
\toprule
$n$ & $(D_0,D_1)(1)$ & $(D_0,D_1)(\tfrac13)$\\
\midrule
21 & (1,2) & (2,26)\\
22 & (2,1) & (2,13)\\
23 & (1,2) & (2,26)\\
24 & (2,1) & (2,13)\\
25 & (1,2) & (2,26)\\
26 & (2,1) & (2,3)\\
27 & (1,2) & (2,26)\\
28 & (2,1) & (2,13)\\
29 & (1,2) & (2,26)\\
30 & (2,1) & (2,13)\\
31 & (1,2) & (2,26)\\
32 & (2,1) & (2,13)\\
\bottomrule
\end{tabular}
\end{minipage}\hfill
\begin{minipage}[t]{0.49\textwidth}
\centering
\textbf{Example 4} ($x^3=2x^2+x+2$)\\[2pt]
\begin{tabular}{r|c|c}
\toprule
$n$ & $(D_0,D_1)(1)$ & $(D_0,D_1)(\tfrac13)$\\
\midrule
21 & (0,3) & (0,26)\\
22 & (2,1) & (2,13)\\
23 & (2,1) & (2,26)\\
24 & (0,3) & (0,13)\\
25 & (2,1) & (2,26)\\
26 & (2,1) & (2,3)\\
27 & (0,3) & (0,26)\\
28 & (0,3) & (0,13)\\
29 & (2,1) & (2,26)\\
30 & (0,3) & (0,13)\\
31 & (0,3) & (0,26)\\
32 & (2,1) & (2,13)\\
\bottomrule
\end{tabular}
\end{minipage}
\caption{Preperiod and period of $d_{\beta^n}(1)$ and $d_{\beta^n}(1/3)$ in base
$\beta^n$, for $n=21,\dots,32$ (Examples~3 and~4 of the paper)}
\label{tab1}
\end{table} 
More precisely, we observe that:

\emph{(a)~The periods are identical.} The last column is the same in the two
tables: $26,13,26,13,26,3,26,13,26,13,26,13.$
Indeed, we shall see in Section~5, the periods $D_1(p/q,\beta^n)$ depend only on the
coefficients of the minimal polynomial of $\beta^n$ modulo $q$
for sufficiently large $n$. In this case, we have $x^3-2x^2-x+1\equiv x^3-2x^2-x-2 \pmod 3$. 

\emph{(b)~The total length for $1$ is always $3=d$} in both tables, but
it splits as $(0,3)$ or $(2,1)$ in Example~4 and as $(1,2)$ or $(2,1)$ in Example~3.
We prove this fact in Theorem~\ref{Main} and Proposition \ref{PrePeriod}.

\emph(c)~For $1/3$ the preperiod is the constant $2$ in 
Example~3, whereas in Example~4 it takes the values $2$ and $0$ but we do not find a period.
Moreover, we have
$$
D_0(1,\beta^n)=D_0(1/3,\beta^n)=\begin{cases} 0 & \Re(\gamma^n)\ge 0\\
                               2 & \Re(\gamma^n)<0
                               \end{cases}
$$ for sufficiently large $n$, 
where $\gamma\in \C\setminus \R$ is a conjugate of $\beta$. This is a coding of irrational rotation, called
Rote sequence 
and therefore it is non periodic. Theorem \ref{Explicit} gives the total
description of this phenomenon.

Finally we mention on a related work by Bertrand-Mathis~\cite{BM12}.
She considered beta expansion in Pisot power bases
$(\beta^{n})_{n\ge1}$ and showed that
the set
$\{n\ge1:\ D(1,\beta^{n})=d\}$  
is relatively dense in $\N$.
Our Theorem~\ref{Main} shows that 
$D(1,\beta^{n})=d$ for all  sufficiently large $n$ 
, i.e., the set is cofinite in $\N$. 
The behaviour of the Parry property under taking powers was also studied
recently by Hare and Hichri \cite{HH} in the wider class of Perron numbers.

\subsection*{Organization of the paper :}

The paper is organized as follows. Section~2 introduces
the algebraic preliminaries and establishes the general
estimate
of the length of preperiod and period for $x\in \Z[\beta]\cap [0,1)$. 
Section~3 studies the expansion of $1$ and
proves that the total length is a constant $d$ for sufficiently large $n$. 
Section~4 extends the method to rational numbers and 
develops an algorithm to expand rational numbers. We clarify
the mechanisim how the preperiod is decided. 
Finally, Section~5 gives the precise description of the
dependence of the preperiod and period on the exponent,
including the characterization of eventual periodicity
of the period sequence. Several examples
illustrate the different possible behaviors.

\section{Preliminaries and the bound of total periods}
Denote by $\beta=\beta_1$ a Pisot number of degree $d$
whose conjugates $\beta_j$ satisfies
$$
\beta=\beta_1>1>|\beta_2|\ge |\beta_3|\ge \dots \ge |\beta_d|.
$$

The next two lemmas may be known.

\begin{lem}
\label{Abs}
If $|\beta_i|=|\beta_j|$ for some $i\neq j$ then $\beta_i$ and $\beta_j$
are complex conjugates.
\end{lem}

\begin{proof}
Assume that $|\beta_i|=|\beta_j|$ and they are not complex conjugates. 
At least, one of $\beta_i$ and $\beta_j$ is not a real number. Indeed,
if $\beta_i=-\beta_j\in \R$ then applying Galois conjugate which send $\beta_i$
to $\beta$ we obtain a contradiction by comparing their modulus. 
Therefore we assume that $\beta_i$
is not a real number. 
Then
we have
$$
\beta_i \overline{\beta_i}=\beta_j \overline{\beta_j}
$$
with $\beta_i \neq \beta_j$ and $\beta_i\neq \overline{\beta_j}$.
Applying Galois conjugate which send $\beta_i$ to $\beta$,
we have
$$
\beta \beta_k=\beta_{\ell} \beta_{m}
$$
where $\beta_k,\beta_{\ell},\beta_m$  are strictly
within the unit disk
and we obtain
$$
\left|\beta \prod_{j=2}^d \beta_j\right|\leq\left|\beta_{\ell}\beta_m \prod_{2\le j\neq k} \beta_j\right|<1.
$$
Since
$$
\beta \prod_{j=2}^{d} \beta_j
$$
is an integer, we obtain $\beta=0$; a contradiction.
\end{proof}

\begin{lem}
\label{Indep}
Let $\beta$ be a Pisot number having $2s$ complex conjugates
$$
\beta_{i_1},\overline{\beta_{i_1}},\dots, \beta_{i_s},\overline{\beta_{i_s}}.
$$
If $\beta_{i_1}^{m_1}\beta_{i_2}^{m_2}\dots \beta_{i_s}^{m_s}$ with $m_i\in \Z$
is real number then $m_1=m_2=\dots =m_s=0$.
\end{lem}

\begin{proof}
Assume that 
$\beta_{i_1}^{m_1}\beta_{i_2}^{m_2}\dots \beta_{i_s}^{m_s}$
is a real number and $(m_1,m_2,\dots,m_s)\neq (0,\dots,0)$.
We may assume that $|m_1|\ge |m_2|\ge \dots \ge |m_s|$ and $m_1\ge 1$. 
Since
$$\prod_{k=1}^s\beta_{i_k}^{m_k}=\prod_{k=1}^s \overline{\beta_{i_k}}^{m_k}
$$
is a multiplicative relation among distinct 
$2s$ conjugates of $\beta$, we multiply
$(\beta_{i_k} \overline{\beta_{i_k}})^{|m_k|}$ when $m_k<0$
and apply
a conjugate map which send $\beta_{i_1}\mapsto \beta$ to obtain
$$
\beta^{m_1} \prod_{k=2}^s \beta_{j_k}^{|m_k|} = \prod_{k=1}^{s} \beta_{h_k}^{|m_k|}   
$$
where $\{j_0,\dots,j_s,h_1,\dots, h_s\}$ is a subset of distinct $2s-1$ elements of
$\{2,\dots, d\}$.

Now we have a contradiction:
$$
\left|\beta^{m_1} \prod_{k=2}^s \beta_{j_k}^{|m_k|}\right| \ge \left|\left(\beta \prod_{k=2}^s \beta_{j_k}\right)^{m_1}
\right|
> 1 > \prod_{k=2}^{s} \left|\beta_{h_k}^{|m_k|}\right|
$$
since
$$
\left|\beta \prod_{i=2}^d \beta_i\right|\ge 1. 
$$

\begin{lem}
\label{Baker}
For an algebraic number $\alpha\in \C\setminus \R$,
if $\alpha/\overline{\alpha}$  is not a root 
of unity, then 
there exists an effectively computable
constant $\kappa=\kappa(\alpha)>0$ that
$$
|1+(\alpha/\overline{\alpha})^n| > n^{-\kappa}
$$
for all integers  $n \geq 2$.
\end{lem}

\begin{proof} This is a special form of A.~Baker's theorem on the
sum of logarithms of algebraic numbers, see \cite{Baker77}.
\end{proof}

We are interested in the Conjecture \ref{UB}.
Note that the expected 
bound $C$
is independent of $n$ and the 
coefficients of the minimal polynomial of $\beta$. First we demonstrate that this conjecture is valid for $d=2$ but probably 
not so easy in $d\ge 3$. Then we give several evidences in the later 
discussion.

Let
$$
x^d-c_{d-1}(n)x^{d-1}-\dots -c_1(n) x -c_0(n)
$$
be the minimal polynomial of $\beta^n$. To study the size of the period, it is
suitable to use the Brunotte basis:
\begin{align*}
B&= (b_0,\dots,b_{d-1}):=\\
&\{1, \beta^n-c_{d-1}(n), \beta^{2n} -c_{d-1}(n) \beta^n -c_{d-2}(n), \dots,\beta^{(d-1)n}-c_{d-1}(n)b^{(d-2)n} \dots -c_1(n) \}\\
&=
\{1, \beta^n,\beta^{2n},\dots, \beta^{(d-1)n}\}A\\
\end{align*}
with
$$
A:=
\begin{pmatrix}
     1 & -c_{d-1} & -c_{d-2} & \dots & \dots & -c_{2}& -c_{1} \\
     0 & 1 & -c_{d-1} & -c_{d-2} & \dots &  & -c_{2} \\
\vdots & 0  &  1      &   \ddots       &       &  & \vdots\\
\vdots &     &  \ddots      &  \ddots        &  \ddots     &  & \vdots\\
\vdots &    &       &   0    &    1  & -c_{d-1}  & -c_{d-2}\\
\vdots &    &        &          &    0   & 1     & -c_{d-1}\\
     0 & \dots  &   \dots  &  \dots        &   \dots   &   0    & 1\\
\end{pmatrix}
$$

The advantage of using Brunotte basis is that for any  $z=B (z_d,z_{d-1},\dots,z_2, z_1)^T$ with $z_i\in \Q$, 
 we have $T_{\beta^n}(z) = B(z_{d+1},z_d,\dots, z_3,z_2)^T$ with
a $z_{d+1}\in \Q$
which satisfies
$$ z_{d+1}= c_{d-1}(n)z_d+\dots + c_0(n) z_1 -\lfloor \beta^nz\rfloor  $$

and 

$$
0\le z_{d+1}+c_{d-1}(n)z_d+\dots + c_0(n) z_1 < \beta^n.
$$

We use this property to estimate 
the size of the period.

\begin{thm}
\label{Bound}
Let $\beta$ be a Pisot number of degree $d$.
There exist 
a constant $C=C(d)$ and a positive integer $n_0=n_0(\beta)$ 
that for any
$z\in \frac 1q \Z[\beta]\cap [0,1]$, 
the period of the expansion of $z$ in base $\beta^n\ (n\ge n_0)$
is not greater than $(n^{\kappa}q)^d C /|\beta_2\dots \beta_{d-1}|^{nd}$.
\end{thm}

\begin{proof}

Let $\beta = \beta_1$ be a Pisot number of degree $d \ge 2$. 
Its conjugates satisfy
\[
\beta_1 > 1 > |\beta_2| \ge |\beta_3| \ge \dots \ge |\beta_d|.
\]

First, it will be useful to note that according to Lemma \ref{Abs} and Lemma \ref{Baker} we have respectively:

\begin{enumerate}

\item  The modulus \(|\beta_2|, |\beta_3|, \dots, |\beta_d|\) are all distinct except for pairs of complex conjugates which have the same modulus.
\item If \(\beta_i\) and \(\beta_{i+1}\) are complex conjugates, then setting \(\alpha = \beta_i\) (note here that $\alpha$ is not a root of unity), we obtain
\[
|\beta_i^n - \beta_{i+1}^n| = |\beta_i|^n \cdot \left|\left(\frac{\beta_i}{\overline{\beta_i}}\right)^n - 1\right| > |\beta_i|^n \cdot n^{-\kappa}.
\]
 
\end{enumerate}

Consequently, for all  pairs  $i<j$ and for $n$ large enough, we trivially have
\[
C_{ij} |\beta_i|^n \geq |\beta_i^n - \beta_j^n| \ge \frac{c_{ij}}{n^{\kappa}} \, |\beta_i|^n
\]
where \(c_{ij}\)  and $C_{ij}$ are  a positive constants with $\kappa \neq 0 $ only if $j=i+1$ and $\beta_i , \beta_{i+1}$ are complex conjugates.    (Note when  $\beta_j $ and $\beta_i$   are of different modulus  \(1 - |\beta_j/\beta_i|^n\), is harmless than 2 for n large enough and  tends to 1)

We fix an integer $q \ge 1$ and consider $z \in \frac{1}{q}\mathbb{Z}[\beta] \cap [0,1]$.  Then $z$ can be  uniquely written in Brunotte basis  as
\[
z = \frac{1}{q}B(x_d, x_{d-1}, \dots, x_1)^T, \qquad x_i \in \mathbb{Z}.
\]

For $n \ge 1$, we write the beta  expansion of $z$ in base $\beta^n$ in the form:
\[
z = \sum_{i=1}^{\infty} \frac{a_i(n)}{\beta^{n i}}, \qquad a_i(n) \in \mathbb{Z} \cap [0, \beta^n).
\]

For our purpose, we need  to  study the $T_{\beta^n}$-orbit of $z$  
$$
T_{\beta^n}(z)=\beta^n z- a_1(n),
$$
$$
 T_{\beta^n}^2(z)= \beta^n(\beta^n z-a_1(n))-a_2(n), 
$$
$$
T_{\beta^n}^3(z)=\beta^n(\beta^n(\beta^n z-a_1(n))-a_2(n))-a_3(n),\dots.
$$
 Note that, for any integer  $m\geq 1$, each element of $T_{\beta^n}$-orbit of $z$  can be written as:
\[
T_{\beta^n}^m(z) = \frac{1}{q} B (x_{m+d}, x_{m+d-1}, \dots, x_{m})^T, \qquad x_i \in \mathbb{Z}.
\]

Applying  the $d-1$ Galois embeddings $\sigma_i : \beta \mapsto \beta_i$ for $i=2,\dots,d$. 
Let $z_i = \sigma_i(z)$ and $B_i$ be the image of the Brunotte basis under $\sigma_i$. 
Then for each $m$,
\[
\sigma_i(T_{\beta^n}^m(z)) = \frac{1}{q} B_i (x_{m+d}, \dots, x_m)^T.
\]

 This allows us to write what follows: 
$$
\frac 1q
\tilde{B}
\begin{pmatrix}
x_{m+d}\\
x_{m+d-1}\\
\vdots\\
x_m
\end{pmatrix}=\begin{pmatrix}
y_{1}\\
y_{2}\\
\vdots\\
y_d
\end{pmatrix}
$$
with

$$
\tilde{B}=U A
\quad \text{ with } \quad
U=\begin{pmatrix}
1 & \beta_1^n & \beta_1^{2n} & \dots & \beta_1^{(d-1)n}\\
1 & \beta_2^n & \beta_2^{2n} & \dots & \beta_2^{(d-1)n}\\
\vdots &  &  & \vdots & \vdots\\
1 & \beta_d^n & \beta_d^{2n} & \dots & \beta_d^{(d-1)n}\\
\end{pmatrix}.
$$

$$
y_{1}=T_{\beta^n}^m(z)\in [0,1],
$$
and 
$$
\left|y_{i}\right| =|\sigma_i(T_{\beta^n}^m(z))| = \left|\beta_i^{nm}z_i-\sum_{j=1}^m \beta_i^{(m-j)n} 
a_j(n)\right|\le |z_i \beta_i^{nm}|+
\frac {\lfloor \beta^n\rfloor}{1-|\beta_i^n|}\quad (i=2,\dots, d)
$$

Since $|\beta_i| < 1$ for $i\ge 2$, for large enough $m$ (say $m \ge m_1(\beta,z)$) we have $|\beta_i^{n m}|$ extremely small. Hence,
there exists $m_1:=m_1(\beta,z)\in \N$ that $m\ge m_1$ implies 
$|z_i \beta_i^{nm}|<1$ for $i=2,\dots,d$.
 Now, in order to estimate the value of $|x_m|$, we multiply  the inverse matrix of $\frac 1q
\tilde{B}$ and  as  the matrix $A^{-1}$ has no influence, we get :

$$
|x_m|\le 
\frac q{|\det(U)|} 
\left(
|f_1|,|f_2| ,\dots, |f_d| 
\right)
\left(1, 
1+\frac{\beta_1^n}{1-|\beta_2^n|},
1+\frac{\beta_1^n}{1-|\beta_3^n|},\dots,
1+\frac{\beta_1^n}{1-|\beta_{d}^n|}\right)^T
$$

where $f_1,f_2 ,\dots, f_d$   are the cofactors  forming the last row of $adj(U)$.

As the matrix $U$ is of Vandermonde form, its determinant satisfies
\[
\det(U) = \prod_{1 \le i < j \le d} (\beta_j^n - \beta_i^n).
\]
Using  the starting point  of our  proof we get :
\[
C_1 \left| \beta_1^{(d-1)n} \beta_2^{(d-2)n} \cdots \beta_{d-1}^{n} \right| \ge |\det(U)| \ge \frac{C_2}{n^\kappa} \left| \beta_1^{(d-1)n} \beta_2^{(d-2)n} \cdots \beta_{d-1}^{n} \right|,
\]
where $C_1,C_2>0$ depend only on $d$, and $\kappa = \kappa(\beta) > 0$ comes from  Lemma \ref{Baker} and  appears only  when some conjugate are  non-real.

Similarly, each cofactor \(f_j\)  is the determinant of a \((d-1)\times(d-1)\) submatrix. It therefore consists of a product of \(d-1\) differences \(\beta_i^n - \beta_j^n\), with one row and one column omitted.  For $j=1$, we have

\[
|f_1|\leq C_1 \left| \beta_2^{(d-2)n} \beta_2^{(d-3)n} \cdots \beta_{d-1}^{n} \right|\quad \text{(if we omit the first row and last column)}.
\]

which gives $$
|f_1|=O(1)
$$
For $j=2\ldots d$, the dominant product is obtained when we omit the last row and last column.
 Hence we obtain
\[
|f_j|\leq C_1 \left|\beta_1^{(d-2)n}\beta_2^{(d-3)n}\dots\beta_{d-2}^{n}\right|
\]

Summarizing these we have
$$
|x_m| \le \frac{C_1n^{\kappa}(1-|\beta_2|^n)^{-1}dq}
{C_2|\beta_2\beta_3\dots \beta_{d-1}|^n}
$$
for $n\ge n_0(\beta)$.
Thus the cardinality of the set
$$
\{(x_{m+d-1},x_{m+d-2},\dots, x_m)\ |\ m\in \N \}
$$
is bounded by $(n^{\kappa}q/|\beta_2\beta_3\dots\beta_{d-1}|^n)^d C$
with a positive constant $C=C(d)$.
\end{proof}

When $d=2$, the factor $n^{\kappa}$ does not exists because
there is no complex conjugates, and we have:

\begin{cor}
\label{Quad}
Conjecture is valid for $d=2$.
\end{cor}

However, when $d\ge 3$, the bound of Theorem \ref{Bound} grows exponentially with respect to $n$.

\section{ Beta  Expansion of 1 in \(\beta^n\)  base}

We start first by showing the following useful Lemma:
 
\begin{lem} 
\label{Dominant}
Let   $\beta $ be a Pisot number of degree $d\geq2 $. For any  integer  $n\geq1$,  we denote by  $
P_n(x)=x^d -\sum_{j=1}^d c_j(n) x^{d-j}$ the minimal of $\beta^n$.   Then there exists an integer $n_0$
  such that for all $n\geq n_0$, we have:
\begin{equation}
c_1(n)>|c_2(n)|>\dots >|c_d(n)|
\end{equation}
and moreover 
\begin{equation}
\label{Dom}
|c_j(n)|> 1+\sum_{i>j} |c_i(n)| 
\end{equation}
for $j\le d-1$. 

\end{lem}
\begin{proof}
It is easy to see that $\beta^n$ is also a Pisot number of degree $d$. 
Let $$
P_n(x)=x^d -\sum_{j=1}^d c_j(n) x^{d-j} = \prod_{i=1}^d (x-\beta_i^n)
$$ be the minimum polynomial of $\beta^n$. 
By using Lemma \ref{Abs} and Lemma \ref{Baker}, there exist
positive constants $C_1,C_2$ that
$$
\beta^n+ d \ge c_1(n) \ge \beta^n-d
$$
and
$$
C_1 \prod_{i=1}^j |\beta_i|^n \ge |c_j(n)| \ge 
\frac{C_2}{n^{\kappa}} \prod_{i=1}^j |\beta_i|^n
$$
hold for $j\ge 2$. 
Indeed, if $\beta_j=\overline{\beta_{j+1}}$ then
we have
\begin{align*}
|c_j(n)|
&=\left|\left((\beta_j\prod_{i=1}^{j-1}\beta_i)^n+(\beta_{j+1}\prod_{i=1}^{j-1}\beta_i)^n\right)\left(1+O\left(\left|\frac{\beta_{j+2}}{\beta_{j+1}}\right|^n\right)\right)\right|\\
&=\left|\left(\beta_j \prod_{i=1}^{j-1}\beta_i\right)^n 
\left(1+\left(\frac{\beta_{j+1}}{\beta_{j}}\right)^n\right)
\left(1+O\left(\left|\frac{\beta_{j+2}}{\beta_{j+1}}\right|^n\right)\right)\right|,
\end{align*}
and we apply Lemma \ref{Baker}, and use 
$|\beta_{j+2}|<|\beta_{j+1}|=|\beta_j|$
by Lemma \ref{Dom}.
Consequently we have
$$
c_1(n)>|c_2(n)|>\dots >|c_d(n)|
$$
and moreover 
$$
|c_j(n)|> 1+\sum_{i>j} |c_i(n)|
$$
for sufficiently large $n$. 
\end{proof}

Now we show the following result:

\begin{thm}
\label{Main}
For a Pisot number of degree $d$, we have $D(1,\beta^n)= d$
for sufficiently large $n$.
\end{thm}

\begin{proof}

Using the same notation as above we have the two following cases: 

If $c_j(n)>0$ for $j=1,\dots d$, then 
$$
d_{\beta^n}(1-0)=\left(c_1(n)\dots c_{d-1}(n)(c_d(n)-1)\right)^{\infty}.
$$
If $c_j(n)<0$ for some $j$, then take the minimum index $k\ge 2$ 
that $c_k(n)<0$.
Let $\sigma$ be the right shift on the additive 
group $\Z^{\N}$ defined by
$$
(x_1,x_2,\dots) \mapsto (0,x_1,x_2,\dots).
$$
Then we have
\begin{align*}
&
\sum_{t=0}^{\infty} \sigma^{t(k-1)}(-1,c_1,c_2,\dots, c_d, 0,\dots )\\ 
&= (-1,c_1,\dots, c_{k-2},c_{k-1}-1,c_1+c_{k},c_2+c_{k+1}, \dots )\\
&=(d_0,d_1,d_2,\dots )
\end{align*}
Putting $c_0=-1$, the general term is written as
$$
\sum_{j=0}^{\ell} c_{s+(k-1)j}
$$
with $s\in \{0,1,\dots,k-2\}$ and
$\ell \in \{0,1,\dots, \lfloor \frac {d-s}{k-1} \rfloor\}$.
For $\ell=0$, we have $d_i=c_i$ for $i\le
k-2$, and $c_1=d_1>d_2>\dots>d_{k-2}$.
Hereafter we assume that $\ell>0$.
If 
$s=0$ and $k=2$
then the dominant term is $c_{1}>0$, we obtain
$$
0\le c_{1}-\sum_{j\ge 2}|c_{j}|\le 
\sum_{j\ge 0} c_{j}\le
c_{1}+c_2+ \sum_{j\ge 3}|c_{j}| < c_{1}.
$$
since $c_2+ \sum_{j\ge 3}|c_{j}|<0$ by (\ref{Dom}).
Similarly by using (\ref{Dom}), if $s=0$ and $k>2$
then the dominant term is $c_{k-1}>0$ and we obtain
$$
0\le -1+c_{k-1}-\sum_{j\ge 2}|c_{(k-1)j}|\le 
\sum_{j\ge 0} c_{(k-1)j}\le
c_{k-1}+\sum_{j\ge 2}|c_{(k-1)j}| < c_{1}.
$$
If $s=1$, the dominant term is $c_1$ and
$$
0\le c_{1}-\sum_{j\ge 2}|c_{1+(k-1)j}|\le
\sum_{j\ge 0} c_{1+(k-1)j}\le c_{1}+c_k+\sum_{j\ge 2}|c_{1+(k-1)j}| < c_{1},
$$
since $c_k+\sum_{j\ge 2}|c_{1+(k-1)j}|<0$ by (\ref{Dom}).
If $1<s\le k-2$, the dominant term is $c_s>0$ and
$$
0\le c_{s}-\sum_{j\ge 2}|c_{s+(k-1)j}|\le
\sum_{j\ge 0} c_{s+(k-1)j}
\le
c_{s}+\sum_{j\ge 2}|c_{s+(k-1)j}| < c_{1}
$$
Therefore we have
$$
d_{\beta^n}(1-0)=d_1d_2\dots 
$$
where $d_1=c_1$ and $0\le d_j<c_1$ for $j\ge 2$ by Parry's criterion. 
To see the period of the expansion,
we use the formal power series:
$$
\sum_{i=0}^{\infty}d_i x^i=
\frac{\sum_{i=0}^d c_i x^i}{1-x^{k-1}}=P(x)+\frac {Q(x)}{1-x^{k-1}}
$$
with $\deg Q(x)\le k-2$
and $\deg P(x)=d-k+1$. 
Since
$$
\frac 1{1-x^{k-1}}= \sum_{i=0}^{\infty} x^{(k-1)i},
$$
we may write
$$
\frac {Q(x)}{1-x^{k-1}}=\sum_{m=0}^{\infty} q_{(m\bmod{k-1})} x^m
$$
with $Q(x)=\sum_{i=0}^{k-2} q_i x^i$.
Thus the preperiod length is $d-k+1$
(the first term $-1$ is not counted), and the period length is a divisor of
$k-1$. Thus we have $D(1,\beta^n)\le d$. On the other hand, $\beta^n$ is
of degree $d$, we must have $D(1,\beta^n)\ge d$.
\end{proof}

\begin{rem}
Note that the preperiod length $d-k+1$ is determined by the
degree of $P(x)$, and the period is determined by 
$q_0q_1\dots q_{k-2}$. By Theorem \ref{Main}, it must be a 
primitive word, i.e., it is not a power of a proper subword.
\end{rem}
\begin{cor}
 For any   Pisot number $\beta$,   there exist a constant $M$ such that for $D(1,\beta^n) \leq M$ , $\forall n\in \mathbb{N}$. 
\end{cor}

\begin{proof}
We can take $M=\max \{ D(1,\beta^n) ; 1\leq n\leq n_0 \}$ with $n_0$ in Lemma~3.
\end{proof}

\section{Generalization to Rational Numbers \(p/q\) and Modular Algorithm}

The method of Theorem \ref{Main} can be generalized to the expansion of
a rational number $p/q\in (0,1)$. We note first that  using the same arguments and  notation as in section 1, we can choose $n_0\in \N$ that
for $n\ge n_0$, 
\begin{equation}
\label{Dom2}
c_1(n)>|c_2(n)|>\dots >|c_d(n)| \quad \text{and} \quad
|c_j(n)|> 2q \left(1+\sum_{i>j} |c_i(n)|\right)
\end{equation}
for $j\le d-1$.

In this case, the shifted addition is performed on the infinite word of
$((1/q)\Z)^{\N}$. 
The main result of this section is the following Theorem:

\begin{thm}
\label{Main2}
Let $\beta$ be a Pisot number of degree $d$, and let $\frac{p}{q} \in (0,1)$.  
Then there exists an integer $n_0$ such that for all $n \ge n_0$, the total length (preperiod plus period) of the $\beta^n$-expansion of $\frac{p}{q}$, denoted by $D(p/q,\beta^n)$, satisfies
\[
D(p/q,\beta^n) \le d - 1 + J_d(q),
\]
where $J_d(q)$ is the Jordan totient function
\[
J_d(q) = q^d \prod_{\ell \mid q} \left(1 - \frac{1}{\ell^d}\right)
\]
where $\ell$ are taken over prime divisors of $q$.
When $r=(c_d(n),q)>1$, we have a better estimate 
$$
D(p/q,\beta^n)\le 2d-1+\frac{q^d}r \prod_{\ell \mid q} \left(1 - \frac{GCD(r,\ell)}{\ell^d} \right).
$$
\end{thm}



\begin{proof}

\textbf{Part I: Construction of an expansion by integers:}
\medskip

Set $\xi_0=(\xi_0(0),\xi_0(1), \dots)=\left(\frac pq, 0, 0,\dots \right).$
For $m\ge 0$, we define
\begin{equation}
\label{ShiftAdd}
\xi_{m+1}:=
\xi_m+\sigma^{m}\left( \left(-\frac {t_m}q, \frac{t_m c_1(n)}q, \frac{t_m c_2(n)}q, \dots, \frac{t_m c_d(n)}q, 0, \dots \right) \right)
\end{equation}
where $t_m\in \{0,1,\dots q-1\}$ with $t_m\equiv q \xi_{m}(m) \pmod{q}$.
As $t_0=p$, we get 
$$
\xi_{1}:=
\left(0, \frac{ pc_1(n)}q, \frac{pc_2(n)}q, \dots, \frac{pc_d(n)}q, 0, \dots \right)
$$  
Obviously,  we have $\xi_1(0)=\xi_2(0)=0$, $\xi_1(1)=pc_1(n)/q >0$. 
As $t_1\equiv q \xi_{1}(1) \pmod{q}$, the entry 
$\xi_2(1)=\frac{ pc_1(n)-t_1}q $ is a strictly  positive integer less than $c_1(n)$.
Iterating this, it is clear that
$\xi_{m+1}$ and $\xi_m$ share the prefix of length $m-1$
and $\xi_{m}(i)\in \Z$ for $i\le m$.
Moreover, by the choice of $t_m$ and (\ref{Dom2}) we see that
$$
\xi_m(i)\in [-c_1(n)+1,c_1(n)-1]\cap \Z 
$$
holds for all $i\le m$ 
by induction.
Set $\tilde{\xi}=\lim_{m\to \infty} \xi_m
$ in the sequence topology, i.e., $\tilde{\xi}(m)=\xi_{m+1}(m)$
for $m\in \N$. We obtained the expansion of $p/q$ by integer digits, i.e., 
\begin{equation}
\label{SemiAdmissible}
\frac pq = \sum_{i=1}^{\infty} \frac{\tilde{\xi}(i)}{\beta^i}, \quad
\tilde{\xi}(i)\in [-c_1(n)+1,c_1(n)-1]\cap \Z
\end{equation}
but some of the digits may be negative.  
Now we show that $(t_m)$ is eventually periodic.
Extracting the essential part modulo $q$, we define
$$
\nu_m:=
(q\xi_m(m),q \xi_m(m+1), \dots, q\xi_m(m+d-1)) \bmod{q}
\in (\Z/q\Z)^d.
$$
Then we see
$$
\nu_{m+1}=(\nu_m(2),\dots, \nu_m(d),0) + (t_m c_1(n),\dots , t_m c_d(n)) \pmod{q}
$$
with $t_m \equiv \nu_m(1) \pmod{q}$.
This sequence is given by the map 
$$
\psi:
(x_1,\dots,x_d)\mapsto (x_2,\dots, x_d,0)+ x_1 (c_1(n),\dots, c_d(n)) \pmod{q}
$$
from $(\Z/q\Z)^d$ to itself, i.e., $\psi^{m}(\nu_0)=\nu_m$.
Writing them as column vectors, 
the map $\psi$ is the left multiplication of 
a matrix
\begin{equation}
\label{Mat}
A(n):=
\begin{pmatrix}
c_1(n) &1 &0 & \cdots & \cdots & 0\\
c_2(n) &0 & 1 & 0& \cdots& 0\\
c_3(n) & 0 & 0 & 1& \ddots & 0\\
 \vdots  & \vdots &  & \ddots & \ddots & 0\\
c_{d-1}(n) & 0& \cdots  & \cdots & 0& 1\\
c_d(n)& 0& \cdots & \cdots & 0 & 0
\end{pmatrix} \pmod{q}
\end{equation}
in $M_{d\times d}(\Z/q\Z)$. The orbit of this action on the
finite set $(\Z/q\Z)^d$
is eventually periodic.
If $(c_d(n),q)=1$, then the map  $\psi$
is bijective and the orbit
must be purely periodic. Since $c_d(n)=\pm c_d(1)^n$, this condition is equivalent to $(c_d(1),q)=1$. 

The set of cycles
gives a partition of $(\Z/q\Z)^d$ and 
there are cycles of the
form
\begin{equation}
\label{modzero}
(0,\dots,0) \pmod{u} \to (0,\dots,0) \pmod{u}
\end{equation}
for any divisor $u$ of $q$. 
Consequently, the maximal possible period is
the cardinality of the set
\begin{equation}
\label{JordanDef}
    \{ (x_1,x_2,\dots,x_d)\in \{0,1,\dots, q-1\}^d \ |\ \mathrm{GCD}(x_1,x_2,\dots, x_d,q)=1 \}
\end{equation}
given by the Jordan totient function
$$
J_d(q)=q^d \prod_{\ell\mid q} \left(1-\frac 1{\ell^d}\right)
$$
where the product is taken over prime divisor $\ell$'s of $q$.
Set $r=(c_d(n),q)$. If $r=1$, this $J_d(q)$ gives the bound of total period of $(t_m)$.
If $r>1$, then 
by the shape of the matrix (\ref{Mat}), $\nu_m(d)\equiv 0 \pmod{r}$
for $m\ge 1$. Therefore
$$
1+^{\#}
\left.\left\{ (x_1,x_2,\dots,x_d)\in \{0,1,\dots, q-1\}^d \ \right|\ 
\begin{array}{l}\mathrm{GCD}(x_1,x_2,\dots, x_d,q)=1\\ 
x_d \equiv 0 \pmod{r}
\end{array}
\right\}
$$
is the bound of total period of $(t_m)$, which is
$$
1+ \frac{q^d}{r} \prod_{\ell\mid q} \left(1-\frac {GCD(r,\ell)}{\ell^d}\right)
:=1+\tilde{J}_d(q,r)
$$
see Appendix 1.

Note that $\tilde{J}_d(q,1)=J_d(q)$ and
$J_1$ is the Euler totient function.
We see that the period is not greater than $J_d(q)$.
If  $(c_d(1),q)>1$, then 
the map  $\psi$ is not surjective, and the period
is of course not greater than $J_d(q)$. 
This bound $J_d(q)$ is sharp, see Remark \ref{Long}, Examples \ref{Ex1} and \ref{Ex2}.
\medskip

\textbf{Part II: Successive removal of negative digits.}
\medskip

In Part I, we obtained an eventually periodic expansion of $p/q$
by integer digits as in (\ref{SemiAdmissible})
whose total period is bounded by $J_d(q)$.

We define $
j(n):=j$ 
if $j$ is the smallest index that $c_j(n)\le 0$. If $c_k(n)\ge 0$ for all $k$, set $j(n):=d+1$.
If $j(n)=d+1$, then $\tilde{\xi}(m)\in [0,c_1(n)-1]\cap \Z$
and the expansion (\ref{SemiAdmissible})
is already the $\beta$-expansion of $p/q$, 
because the critical digit $c_1(n)$ does not show.
The proof is finished in this case.
Therefore we are interested in the case that $j(n)\le d$, i.e., 
there exists\footnote{By (\ref{Dom2}), we have $c_k(n)<0$.}
a negative $c_k(n)$. Note that $j=j(n)\ge 2$.
Let us consider the set of indices $m$ that $t_m=0$, 
and decompose it into disjoint union of consecutive integers, i.e., 
$$
\{ m\in \N\ |\ t_m=0 \}=\bigcup_{i\ge 1} G_i
$$
with
$$
G_i:=[a_i,b_i]\cap \N, \qquad a_i\le b_i, \ a_{i+1}-b_i\ge 2,\ a_i, b_i\in \N.
$$
For simplicity of notation, we allow this union can be empty, finite or infinite. 
When it is a finite union, the last $G_k$ could be $[a_k,\infty)\cap \N$
and we write $b_k=\infty$ in this case.
If it is an infinite union, then the sequence $(a_i)$ and $(b_i)$ are
eventually periodic since $(t_m)$ is so. Note that if $b_i\neq \infty$,
then $b_i-a_i<d$, since $t_m=t_{m+1}=\dots=t_{m+d-1}=0$ implies $t_{m+j}=0$
for $j\ge d$.

We claim that if $\tilde{\xi}(m)<0$ then there exists $i$ that $m\in G_i$
and $b_i-a_i+1\ge j$, and conversely if $b_i-a_i+1\ge j$ then 
the minimum $m\in [a_i,b_i]\cap \N$ with $\tilde{\xi}(m)<0$
is $a_i+j-1$.
Indeed, if $\tilde{\xi}(m)<0$ and for all $m\in G_i$ we have $b_j-a_i+1<j$,
then take
the smallest integer $k\ge 0$ that
$t_{m-k}\neq 0$. 
We see 
$0\le k\le j-2$ and $t_{m-s}=0$ for $0\le s<k$. But then applying (\ref{ShiftAdd}) at
$m\to m-1-k$, we see
$\tilde{\xi}(m)$ is positive by (\ref{Dom2}), giving a contradiction. Further if $b_i-a_i-1\ge j$ then from
$t_{a_i-1}>0$ and (\ref{Dom2}), we see that
$\tilde{\xi}(a_i+j-1)<0$ and $a_i+j-1$ is the minimum
$m\in [a_i,b_i]\cap \N$ that $\tilde{\xi}(m)<0$.
The claim is proved.
In particular, if for all $i$ we have $b_i-a_i<j-1$, then $\tilde{\xi}(i)\in [0,c_1(n)-1]\cap \Z$
and we have nothing to prove. 

We wish to erase the negative digit $\tilde{\xi}(m)$ 
by adding
\begin{equation}
\label{ShiftAddOne}
\sigma^{m-1}(-1,c_1(n),\dots,c_d(n),0,\dots)
=(\overbrace{0,\dots,0}^{m-1},-1,c_{1}(n),\dots,c_d(n),0,\dots)
.
\end{equation}
Let $m$ be the smallest integer such that $\tilde{\xi}(m)<0$. There exists $i$ that 
$m\in G_i$. By the above claim, we have $m=a_i+j-1$.
If 
$$
j-1\le b_i-a_i<2(j-1),
$$
then the addition of (\ref{ShiftAddOne}) makes all the digits
whose indices in $[a_i,b_i]\cap \N$ positive 
by the condition (\ref{Dom2}). Since $t_{b_i+1}>0$ and (\ref{Dom2}),  
the resulting digits are in $[0,c_1(n)-1]$
for the indices in $[a_i,b_{i+1}]\cap \N$. 
If 
$$
2(j-1)\le b_i-a_i<3(j-1),
$$
then addition of (\ref{ShiftAddOne}) creates a new negative digit
at $m+j-1=a_j+2(j-1)$. Therefore we add
$$
\sigma^{m-1}(-1,c_1(n),\dots,c_d(n),0,\dots)+
\sigma^{m+j-2}(-1,c_1(n),\dots,c_d(n),0,\dots)
$$
which makes all the digits
at indices $[a_i,b_{i+1}]\cap \N$ non-negative. 
In general, 
we add 
\begin{equation}
\label{ShiftAddOne2}
\sum_{k=0}^{s-1} \sigma^{m-1+k(j-1)}(-1,c_1(n),\dots,c_d(n),0,\dots)
\end{equation}
if
$$
s(j-1)\le b_i-a_i<(s+1)(j-1)
$$
which makes the digits at indices $[a_i,b_{i+1}]\cap \N$ non-negative.
Since $t_{b_{i}+1}>0$, the condition (\ref{Dom2}) 
implies that this addition of (\ref{ShiftAddOne2})
does not change 
the sign of $\tilde{\xi}(m)$ for $m>b_{i+1}$, because 
the last positive sum in (\ref{ShiftAdd}) is dominant and 
the influence of the former shifted additions is negligible, 
as in the proof of Theorem \ref{Main}.
In the case $b_k=\infty$, we add 
$$
\sum_{t=0}^{\infty} \sigma^{m-1+t(j-1)}(-1,c_1(n),\dots,c_d(n),0,\dots).
$$
to erase all remaining negative digits.
We iterate this addition at the smallest remaining negative digit 
and obtain the limit of such additions 
$\Xi \in \Z^{\N}$
in the sequence topology. Summarizing Part II, we have 
\begin{equation}
\label{delta_m}
\Xi=\tilde{\xi}+\sum_{k\ge 1} \sigma^{m_k-1}(-1,c_1(n),\dots, c_d(n),0,\dots ) 
\end{equation}
by an increasing sequence $(m_k)_{k\in \N}$ where
$$
\left\{ m_k\ |\ k\ge 1 \right\} = \left\{a_i+t(j-1) \left|
\  1\le t\le \frac {b_i-a_i}{j-1},\ t\in \N\right.
\right\}.
$$
Here $(m_i)$ could be
empty, finite or infinite.
We have $0\le
\Xi(i)<c_1(n)$ for all $i\in \N$, i.e., the expansion never has
the largest digit $c_1(n)$. Therefore by Parry's criterion, 
the sequence is admissible as a beta expansion and coincides with
the expansion of $p/q$. 
Since $(t_m)$ is eventually periodic, the indices $(m_k-1)$
that we perform these shifted additions to erase 
negative digits forms a finite sequence or an eventually 
periodic sequence.
\medskip

\medskip

\textbf{Part III: Bounds of preperiod and  period }

\medskip

We prove Theorem \ref{Main2} when $r=(c_d(n),q)>1$. The case $r=1$ is proved later in Proposition \ref{PrePeriod} in a more precise form.

Since $t_m\equiv \nu_m(1) \pmod{q}$, the sequence $(t_m)$ is eventually periodic and
completely decided by the orbit of $\psi$ of $\nu_0$, which is given by the multiplication of $A(n)$. 
Total period of $(t_m)$ is bounded above by $1+\tilde{J}_d(q,r)$.
Recall that the increasing sequence $(m_k)$ in (\ref{delta_m}) is derived from $(t_m)$. 
We define $$
(\delta_{m}):=\begin{cases} 1 & \text{if}\ m=m_k-1\\
                            0 & \text{otherwise}
                            \end{cases}.
$$ 
This sequence $(\delta_m)$ is finite or eventually periodic. 
It is clear by definition that $(t_m)$ and $(\tilde{t}_m):=\frac 1q(t_m)+(\delta_{m})$ share the
same period.
If either 
the last digit of the preperiod of $(t_m)$ is non-zero or the first digit of the period of $(t_m)$
is non-zero, then $(t_m)$ and $(\tilde{t}_m)$ share of the same preperiod as well. 
If preperiod of $(t_m)$ ends in zero and period start with zero, then we have a possibility that
the preperiod of  $(\tilde{t}_m)$ is longer than the preperiod of $(t_m)$, since 
one of $G_i$ covers the junction of the preperiod and the period and it would 
increase the number of $m_k$'s in $G_i$ when $b_i\neq \infty$.
The total
period of
$(t_m)$ an  $(\tilde{t}_m)$ can be different by at most $d-2$ steps, 
because the $b_i-a_i<d$ in $G_i$. Thus the total period of the sequence of
shifted addition $(\tilde{t}_m)$ 
is bounded by $\tilde{J}_{d}(q,r)+d-1$. 

The total period of 
$\Xi$ could be larger by $+d$ from the one of $(\tilde{t}_m)$, because we
have to wait until all the digits are summed by shifted addition.
For this discussion, the 
next formula gives the simplest case, that may illustrate logic:
$$
\sum_{m=0}^{\infty} \sigma^m (\overbrace{1,1,\dots,1}^{d+1},0,0,\dots)=
(1,2,3,\dots, d,d+1,d+1,\dots),
$$
see Appendix 2 for a detailed proof.
Thus the total period of $\Xi$ does not exceed $2d-1+\tilde{J}_d(q,r)$
when $r>1$. Finally, we show the following

\begin{lem}
If $r>1$, then we have
\label{J}
$$
\tilde{J}_d(q,r)+2^{d-1}\le J_{d}(q).$$
\end{lem}
\begin{proof}
By definition (\ref{JordanDef}), the cases $x_i\in \{1,2\}$ for $i=1,\dots, d$ gives
$$
J_d(q)\ge 2^d-1
$$
for $d\ge 2$ and the case $d=1$ is trivial.
Since
$$
\frac{\tilde{J}_d(q,r)}{J_d(q)}= \frac 1r \prod_{\ell \mid r} \frac{1-\ell^{1-d}}{1-\ell^{-d}}
\le 
\prod_{\ell \mid r} \frac{\ell^{d-1}-1}{\ell^{d}-1}
\le
\frac{2^{d-1}-1}{2^d-1},
$$
we have
$$
J_d(q)-\tilde{J}_d(q,r) \ge J_d(q) \left( 1-\frac{2^{d-1}-1}{2^d-1} \right)= J_d(q) \frac{2^{d-1}}{2^d-1}
\ge 2^{d-1}.
$$
\end{proof}
Lemma \ref{J} show that the bound for $r>1$ is stronger then the one for $r=1$, i.e.,
$$
2d-1+\tilde{J}_d(q,r)\le J_d(q)+d-1.
$$
We finish the proof of Theorem \ref{Main2} for $r>1$.
\end{proof}

\begin{rem}
\label{Long}
The sequence $(\nu_n)_{n=0,1,\dots}$ has the longest 
period $q^d-1$ when $q$ is a prime
and the matrix $A$ 
corresponds to the primitive root of the finite field $GF(q^d)$.
Indeed, assume that
\begin{equation}
\label{Poly}
x^d-\sum_{i=1}^{d} (c_i(n) \bmod{q}) x^{d-i}
\end{equation}
is a primitive polynomial, i.e., a root $\alpha$ of this polynomial 
is a generator of the cyclic group $GF(q^d)^{\times}$.
Then we have $GF(q^d)=GF(q)[\alpha]$ and
an element of $GF(q^d)$ is expressed as $\sum_{i=0}^{d-1} g_i \alpha^i$
with $g_i\in \Z/q\Z$.
Expressing 
this element as a row vector $(g_{d-1},g_{d-2},\dots,g_{0})$, 
the multiplication $x \mapsto \alpha x$
is written as a right multiplication $v\mapsto v A^T$ 
in the base
$\alpha^{d-1},\alpha^{d-2},\dots, 1$ as the
regular representation
for $v\in (\Z/q\Z)^d$.
Since the multiplicative order of $\alpha$ is $q^d-1$, we see
$A^{k}=E_d$ holds for $k=q^d-1$ and $k$ is the minimum positive 
integer with this property,
where $E_d$
is the identity matrix. Thus $\psi^{k}$ is the identity map
for $k=q^d-1$ and $k$ is the minimum with this property.
In general, if 
$q$ is a prime and the polynomial (\ref{Poly}) is irreducible
in $GF(q)[x]$, 
then $A$ is invertible
and the multiplicative order of $A$ is a divisor of $q^d-1$.
\end{rem}

We consider a condition
\begin{itemize}
\item[(*)] There exists $k\ge 2$ that 
$\beta_k\in \C\setminus \R$ 
and $\beta_j<0$ for $2\le j< k$.
\end{itemize}

If $\beta$ is totally real, then
the condition (*) is not
fulfilled.
The proof of Theorems \ref{Main} and \ref{Main2} gives a

\begin{cor}
\label{Ast}
If $\beta$ is a Pisot number, then  the
period of the expansion of rational numbers in $(0,1]$
in base $\beta^n$ for $n=1,2,\dots$ form
an eventually periodic sequences.
If $\beta$ does not satisfy (*), the same is true 
for the preperiod.
\end{cor}

\begin{proof}

We show  that the sequences
\[
(c_1(n),\dots,c_d(n)) \pmod q
\]
is eventually periodic if $\beta$ is a Pisot number.
Let $e_i(x_1,\dots, x_d)$ be the 
 elementary symmetric polynomial of $x_1,\dots,x_d$ of degree $i$.
By using Newton's identity $e_i$ is expressed as a rational
polynomial of 
$p_k=x_1^k+\dots + x_d^k$ for $k=1,\dots, d$. 
Since $(-1)^{j-1}c_j(n)=e_j(\beta_1^n,\dots, \beta_d^n)$, it is
expressed as a rational
polynomial of $$
p_k(\beta_1^n,\dots,\beta_d^n)=\beta_1^{nk}+\dots + \beta_d^{nk}.
$$
Since
$p_k(\beta_1^n,\dots,\beta_d^n)\in \Z$ satisfies a $d+1$ order
linear recurrence relation over $\Z$ whose 
characteristic polynomial is the minimal polynomial of $\beta^k$,
$p_k(\beta_1^n,\dots,\beta_d^n) \pmod{q}\ (n=1,2,\dots)$ 
is periodic in $\Z/q\Z$.
We see $c_j(n) \pmod{q}\ (n=1,2,\dots)$ is periodic.

Let us show that $j(n)\ (n=1,2,\dots)$ is periodic
if $\beta$ is a totally real Pisot number.
$(-1)^{j-1}c_j(n)$ is the sum
of the powers of $\beta_{i_1}\beta_{i_2}\dots \beta_{i_j}$
where $i_1,\dots, i_j$ are distinct elements of $\{1,2,\dots, d\}$.
By Lemma \ref{Abs}, $\beta_i\ (i=1,\dots,d)$ has different modulus
and the dominant term of $c_j(n)$
is
$$
(\beta_1\beta_2\dots \beta_j)^n
$$
and other terms are exponentially smaller than this term, and
does not affect the sign of $c_j(n)$ if $n$
is sufficiently large. 
Thus the sign of $c_j(n)$  are identical or alternates as $n\to n+1$. Therefore
$j(n)$ is periodic
for sufficiently large
$n$.
Finally, assume that if there exist $k\ge 2$ that $\beta_k>0$
and $\beta_j\in \R$ for $j\le k$. 
Then $c_k(n)$ and $c_{k-1}(n)$ have the opposite sign
for sufficiently large $n$. This means $j(n)\le k$ and the above proof
shows that $j(n)$ is periodic.
\end{proof}
\section{The case $(q,c_d(1))=1$}
Hereafter we additionally assume that the denominator $q$ is coprime to $c_d(1)$. We can derive more precise description of periods and preperiods.

\begin{lem}
\label{MO}
Let $A(n)$ be as in (\ref{Mat}) and $(c_d(1),q)=1$. The minimum positive integer $m$ which satisfies
\begin{equation}
\label{Rec}
A(n)^m \begin{pmatrix} 1\\0\\ \vdots \\ 0 \end{pmatrix} = \begin{pmatrix} 1\\0\\ \vdots \\ 0 \end{pmatrix}
\end{equation}
is equal to the multiplicative order of $A(n)$. 
\end{lem}

\begin{proof}
Clearly the multiplicative order of $A(n)$ satisfies 
this equation (\ref{Rec}).
Let $v=(1,0,\dots 0)^T$ and $v_m:=A(n)^m v$.
Then $$v_1= (c_1(n),c_2(n),\dots,c_d(n))^T.$$ 
We see
$$
v_2 \in (c_2(n),c_3(n),\dots, c_d(n),0)^T + \langle v_0,v_1 \rangle,
$$
and
$$
v_3 \in (c_3(n),\dots, c_d(n),0,0)^T + \langle v_0,v_1,v_2 \rangle.
$$
Here $\langle u_1,u_2,\dots, u_{\ell}\rangle$
 denotes the submodule generated over
$\mathbb{Z}/q\mathbb{Z}$ by $u_1,\dots,u_{\ell}$. 

In general, we have
$$
v_m \in (c_m(n),\dots, c_d(n), \overbrace{0,\dots,0}^{m-1})^T + \langle v_0,\dots, v_{m-1} \rangle.
$$
Therefore
\begin{align*}
\det (v_0, v_1, \dots, v_m) &= \det 
\begin{pmatrix} 
1 & c_1 & c_2 & \cdots &c_{d-2} & c_{d-1} \\
0 & c_2 & c_3 & \cdots &c_{d-1} & c_d    \\
0 & c_3 & c_4 & \cdots &c_{d} & 0    \\
\vdots & \vdots &\vdots &\iddots &\iddots & \vdots \\
0 & c_{d-1}& c_d& 0 & \cdots & 0\\
0 & c_d& 0& \cdots & \cdots &0
\end{pmatrix}\\
&=(-1)^{\lfloor d/2 \rfloor} c_d(n)^{d-1}=
\pm c_d(1)^{(d-1)n}.
\end{align*}

Suppose  now that, (\ref{Rec}) is satisfied by the positive integer $m$, then, applying $A(n)^m$ to each basis vector yields
\[
A(n)^m v_j=A(n)^j(A(n)^m v_0)=A(n)^j v_0=v_j.
\]
Thus, $A(n)^m$ fixes every vector of the basis, and consequently 
$$
A(n)^m (v_0, v_1, \dots, v_m) = (v_0, v_1, \dots, v_m)
$$

Which means that 
\[
A(n)^m=E_d.
\]
Hence, $m$ equals  the multiplicative order of $A(n)$.

\end{proof}

\begin{prop}
\label{PrePeriod}
We define $j(n)$ as before.
Take a rational number $p/q\in (0,1)$ that $(c_d(1),q)=1$. Denote by 
$D_0(p/q,\beta^n)$ and $D_1(p/q,\beta^n)$, the preperiod and the period 
of the beta expansion of $p/q$ in base $\beta^n$. 
Then for a sufficiently large $n$, we have
$$
D_0(p/q,\beta^n)=\begin{cases} 0& j(n)=0\\
 (j(n)-1)\left\lfloor \frac {d-1}{j(n)-1} \right\rfloor& \text{otherwise}
\end{cases},
$$
and 
$D_1(p/q,\beta^n)$ 
coincides with the multiplicative order of $A(n)$ in (\ref{Mat}),
which is a periodic function on $n$. 
In particular, $D_0(p/q,\beta^n)$ depends only on $d$ and $j=j(n)$, 
and $D_1(p/q,\beta^n)$ depends only on $(c_1(n),\dots,c_d(n))\pmod{q}$.
\end{prop}

Since the order of $A(n)\bmod{q}$ is bounded by $J_d(q)$, we have 
$$
D(p/q,\beta^n)=D_0(p/q,\beta^n)+D_1(p/q,\beta^n)\le d-1+J_q(d).
$$
This finishes
the proof of Theorem \ref{Main2}.
Let us define $$\Delta_d(t):=\begin{cases} 0 & t=d+1\\
(t-1)\lfloor \frac{d-1}{t-1}\rfloor & t \in \{2,\dots, d\}\end{cases}.$$
Then we have $D_0(p/q,\beta^n)=\Delta_d(j(n))$ for 
$j(n)\in \{2,3,\dots,d,d+1\}$.

\begin{rem}
\label{Diff}
There exists a
stark difference between the expansion of $1$ and the one of
$p/q$.
Theorem \ref{Main} reads 
\begin{align*}
D_0(1,\beta^n)&=d-j(n)+1\\
D_1(1,\beta^n)&=j(n)-1
\end{align*}
for sufficiently large $n$. In contrast, Proposition \ref{PrePeriod}
shows that $D_0(p/q,\beta^n)=\Delta_d(j(n))$ and 
the period is independent of $j(n)$ for the expansion of $p/q\in (0,1)$.
\end{rem}

\begin{proof}
Assume that $c_i(n)\ge 0$ for all $i$. Recalling the proof
of Theorem \ref{Main2},  $t_m$ is purely periodic and 
 $\delta_m=0$ for all $m$. 
This implies that 
$\eta_m$ is purely periodic as well, i.e., $T^\gamma(p/q)=p/q$ for some
$\gamma\ge 1$. 
We see $D_0(p/q,\beta^n)=0$ and $\gamma=D_1(p/q,\beta^n)$
is equal to the multiplicative order of $A(n)$ by Lemma \ref{MO}.

Next we assume that $k:=j(n)\ge 2$. 
We already know that  $t_m$ is 
totally decided  from $(c_1(n),\dots,c_d(n))\pmod{q}$ 
by the map $\psi$.
By the assumption $(c_d(1),q)=1$, $(t_m)$ is purely periodic. 
Applying a similar discussion as in Part 3 of the proof of Theorem \ref{Main2}, 
$(\delta_{m})$ is purely periodic of the same period
since $q>p$ implies $t_1\neq 0$. 
Therefore
$(t_m)$ and $\frac 1q(t_m)+(\delta_{m})$ share the same period $\gamma$
which is 
the multiplicative order of $A(n)$.
We obtain a purely periodic sequence 
$(\tilde{t}_m)=\frac 1q(t_m)+(\delta_{m})$ of period $\gamma$. 

Using formal power series
as in the proof of Theorem \ref{Main}, we see
$$
\sum_{m=0}^{\infty} \tilde{t}_m x^m \left(\sum_{i=0}^d c_{i}(n)x^{i}\right)
=\frac{\left(\sum_{m=0}^{\gamma-1}\tilde{t}_m x^m\right)
\left(\sum_{i=0}^d c_{i}(n)x^{i}\right)}{1-x^\gamma}
=P(x)+
\frac{Q(x)}{1-x^\gamma}
$$  
with $\deg Q\le \gamma-1$, and the preperiod is equal to $\deg P$. 
The period $D_1(p/q,\beta^n)$
is always equal to $\gamma$: the multiplicative order of $A(n) \bmod{q}$.

Hereafter, replacing $\gamma$ by its multiple if it is necessary, 
we assume that $\gamma>d$ for the readability of the proof\footnote{
From Remark \ref{Long}, we see that $\gamma\ge d$, since the
minimum multiplicative order of the invertible matrix (\ref{Mat}) is $d$.
We replace $\gamma$ by $2\gamma$ in the rare case
$\gamma=d$.
}.
Since $c_d(n)\neq
0$, our task is to determine the degree of $\sum_{m=0}^{\gamma-1}\tilde{t}_m x^m$. 
It is not greater than $\gamma-1$, and we have to find the last
non zero digit of the sequence $\tilde{t}_0 \dots \tilde{t}_{\gamma-1}$. 
We observe the first entry of $\eta_m$ and put
$$
\mu_m:=(\xi_m(m),\xi_m(m+1),\dots, \xi_m(m+d))\in \R^{d+1}.
$$
Note that, if we were in the case $j(n)=0$, then 
$\delta_m=0$ and $\tilde{t}_m=t_m$ hold
for all $m$, and we have to
get back to
$$
\mu_{\gamma}=\mu_{0}=\left( \frac {p}q, 0, \dots, 0 \right)\in \R^{d+1}
$$
we see $\tilde{t}_{\gamma-d}=\dots=\tilde{t}_{\gamma-1}=0$. 
Thus in this case,
$\deg (\sum_{m=0}^{\gamma-1}\tilde{t}_m x^m)= \gamma-d-1$ and $P(x)=0$. So we 
obtain $D_0(p/q,\beta^n)=0$ again.

Let us return to our case that $j(n)=k\ge 2$.
We have
$$
\mu_{\gamma}\equiv \left( \frac {p}q, 0, \dots, 0 \right) \pmod{\Z^{d+1}}
$$
by the same reason and consequently we have
$t_{\gamma-d}=\dots=t_{\gamma-1}=0$
and
$t_{\gamma-d-1}>0$. 
As described in Part II of the proof of Theorem \ref{Main2},
the correction mechanism at this block of zeros of length $d$
propagates negative digits by jumps of length
$k-1$. Every time a negative digit occurs, 
a correction creates a new potential negative digit exactly $k-1$ positions later.
This process continues until the index exceeds $d-1$.
Therefore the number of needed  successive corrections is exactly
\[
\left\lfloor\frac{d-1}{k-1}\right\rfloor.
\]
Each correction contributes an increase of $\deg(\sum_{m=0}^{\gamma-1}\tilde{t}_m x^m)$
by $k-1$, and consequently the
preperiod should be equal to  
\[
(k-1)\left\lfloor\frac{d-1}{k-1}\right\rfloor.
\]

\end{proof}

\begin{tabular}{r|l}
$d$& $\Delta_d(t)\ (t=2,\dots,d)$\\
\hline
2&1\\
3&2,2\\
4&3,2,3\\
5&4,4,3,4\\
6&5,4,3,4,5\\ 
7&6,6,6,4,5,6\\
8&7,6,6,4,5,6,7\\
9&8,8,6,8,5,6,7,8\\
10&9,8,9,8,5,6,7,8,9\\
11&10,10,9,8,10,6,7,8,9,10\\
12&11,10,9,8,10,6,7,8,9,10,11\\
13&12,12,12,12,10,12,7,8,9,10,11,12\\
14&13,12,12,12,10,12,7,8,9,10,11,12,13\\
15&14,14,12,12,10,12,14,8,9,10,11,12,13,14\\
16&15,14,15,12,15,12,14,8,9,10,11,12,13,14,15\\
17&16,16,15,16,15,12,14,16,9,10,11,12,13,14,15,16\\
18&17,16,15,16,15,12,14,16,9,10,11,12,13,14,15,16,17\\
19&18,18,18,16,15,18,14,16,18,10,11,12,13,14,15,16,17,18\\
20&19,18,18,16,15,18,14,16,18,10,11,12,13,14,15,16,17,18,19\\
\end{tabular}
\bigskip

From now on, we are interested in the behavior of the bounded sequence
$(D_0(p/q,\beta^n))_{n=1,2,...}$ and $(D_1(p/q,\beta^n))_{n=1,2,...}$
when $(c_d(1),q)=1$. 
A basic question is 
whether it is periodic or not. 

In general
for a Pisot number $\beta$, and $\beta_{i_s},\overline{\beta_{i_s}}
\ (s=1,2,\dots, u)$ are $2u$
complex conjugates of $\beta$ arranged in the decreasing 
order of modulus, and set $\theta_s=\arg \beta_{i_s}$, $\theta_{u+1}:=0$
and $i_0:=0$.
Take the smallest index 
$j_1\ge 2$ that $\beta_{j_1}$ is a positive real number
and the smallest $j_0\ge 2$ that $\beta_{j_0}$ is a real number. 
If $j_i\ (i=0,1)$ does not exist, then we set $j_i=d+1$.
Clearly $j_0\le j_1$.
Define a function
$$
u(n)= \max \{0\le s\le u \ |\ i_s+1 <j_{n \bmod{2}}\}.
$$

Hereafter, we use the usual convention that
the empty sum is zero and the empty product is one.

\begin{thm}
    \label{Explicit}
Under the above notations, for sufficiently large $n$, we have
\begin{align*}
D_0(1,\beta^n)&= d+1-j_{n \bmod 2}\prod_{1\le s\le u(n)} \chi(\theta_{i_s},n)
-\sum_{s=1}^{u(n)} 
i_s \left(1-\chi(\theta_{i_s},n)\right)
\prod_{1\le j<s} \chi(\theta_{i_j},n)
,\\
D_1(1,\beta^n)&= -1+j_{n \bmod 2} \prod_{1\le s\le u(n)} \chi(\theta_{i_s},n)
+
\sum_{s=1}^{u(n)} 
i_s \left(1-\chi(\theta_{i_s},n)\right)
\prod_{1\le j<s} \chi(\theta_{i_j},n)
\end{align*}
and
\begin{align*}
D_0(p/q,\beta^n)&= \Delta_d(j_{n \bmod 2}) \prod_{1\le s\le u(n)} \chi(\theta_{i_s},n)+
\sum_{s=1}^{u(n)} 
\Delta_d(i_s) \left(1-\chi(\theta_{i_s},n)\right)
\prod_{1\le j<s} \chi(\theta_{i_j},n),\\
D_1(p/q,\beta^n)&= \text{Order of } A(n) \bmod{q}\text{ in (\ref{Mat})}.
\end{align*}
Here
$$
\chi(\theta,n)= \begin{cases} 1& \Re(\exp(n\theta\sqrt{-1}))<0\\
0 & \text{otherwise}
\end{cases}.
$$
\end{thm}
Note that
$\Re(\exp(n\theta\sqrt{-1}))$ cannot be $0$ by Lemma \ref{Indep}.
The sequence $(\chi(\theta,n))_{n=1,2,\dots}$ is combinatorially characterized
in \cite{Rote94} as 
a complementary symmetric Rote sequence having an intimate relation to Sturmian sequence.

\begin{proof}

For $D_i(1,\beta^n)\ (i=0,1)$, we only have to show
$$
j(n)=j_{n \bmod 2} \prod_{1\le s\le u(n)} \chi(\theta_{i_s},n)
+
\sum_{s=1}^{u(n)} 
i_s \left(1-\chi(\theta_{i_s},n)\right)
\prod_{1\le j<s} \chi(\theta_{i_j},n)
$$
for sufficiently large $n$ by Remark \ref{Diff}. 
Since 
$c_j(n)$ is asymptotically equal to
$
-\prod_{i=1}^{j}(-\beta_i^n),
$
we have to see when this is negative for
the first time. When $\beta_j\in \C\setminus \R$, we may assume that $\beta_{j-1}\neq
\overline{\beta_j}$. Then the sign is decided by
$$
-\prod_{1\le i<j} (-\beta_j^n)
\times \begin{cases}(-\beta_j^n) & \beta_j\in \R\\
                    (-\beta_j^n - \overline{\beta_j}^n) & \beta_j\in \C \setminus \R\\
                    \end{cases}
$$
and pairs of complex conjugates in the product gives a positive contribution.
Therefore for sufficiently large $n$, $c_j(n)<0$ happens when $\beta_i^n<0$ for 
$\beta_i\in \R$ with $i<j$, and $\beta_j^n>0$ or $\Re(\beta_j^n)>0$.
Therefore we obtain the above formula for $j(n)$.

For $D_0(p/q,\beta^n)$, we can derive a similar formula by using Proposition \ref{PrePeriod}.
We have shown that $D_1(p/q,\beta^n)$ is equal to the multiplicative order of $A(n) \bmod{q}$
in Proposition \ref{PrePeriod}.
\end{proof}

Following Theorems \ref{PerOne} and \ref{Per} are essentially the
consequences of Theorem \ref{Explicit}.

\begin{thm}
\label{PerOne}
Let $\beta$ be a Pisot number of degree $d$.
Then $(D_0(1,\beta^n))_{n=1,2,\dots}$ is not eventually
periodic if and only if the condition (*) holds.
\end{thm}

\begin{proof}
By Remark \ref{Diff} and Corollary \ref{Ast}, 
it suffices to prove that if
(*) is satisfied 
then $(D_0(1,\beta^n))_{n=1,2,\dots}$ is not eventually periodic.
If (*) is satisfied, then $j_1>k+1$.
Therefore, we have
\begin{align*}
D_0(1,\beta^{2n-1})&= d+1-j_{1}\prod_{1\le s\le u(2n-1)} \chi(\theta_{i_s},2n-1)\\
&-\sum_{s=1}^{u(2n-1)} 
i_s \left(1-\chi(\theta_{i_s},2n-1)\right)
\prod_{1\le j<s} \chi(\theta_{i_j},2n-1).
\end{align*}
and
$$
D_0(1,\beta^{2n-1})\ \begin{cases}= d+1-i_1 & \chi(\theta_{i_1},2n-1)=0\\
<d+1-i_1 & \chi(\theta_{i_1},2n-1)=1.
\end{cases}
$$
Since $\chi(\theta_{i_1},2n-1)$ becomes $0$ or $1$ non-periodically, we obtain the result.

\end{proof}


\begin{thm}
\label{Per}
Let $p/q\in (0,1)$ and 
$\beta$ be a Pisot number of degree $d$ and $(q,c_d(1))=1$.
Then $(D(p/q,\beta^n))_{n=1,2,\dots}$ is periodic if and only if
$\beta$ does not satisfy (*), or
$\beta$ satisfies (*) and 
there exists $\ell\ge 2$
 with $\beta_{\ell}>0$ and $\Delta_d(\ell)=d-1$
satisfying the following three conditions:
\begin{enumerate}
\item if $2\le j<\ell$ and $\beta_j\in \R$ then $\beta_j<0$,
\item if there exists $j$ which satisfies (1), then
$\Delta_d(j)=d-1$ holds for the smallest such $j$,
\item if $\beta_j, \beta_{j+1}$ with $j+1<\ell$
are complex conjugates, then $\Delta_d(j)=d-1$.
\end{enumerate}
\end{thm}

\begin{proof}
By Proposition~1, it is clear that  eventual periodicity of
$D(p/q,\beta^n)$ is equivalent to eventual periodicity of the preperiod
sequence
$
D_0(p/q,\beta^n).
$
If the condition (*) is not satisfied, then $(D_0(p/q,\beta^n))_{n=1,2,\dots}$ is eventually
periodic by Corollary \ref{Ast}. 
Hereafter we assume that $\beta$ satisfies (*) 
and choose an $\ell\ge 2$ that 
$\beta_{\ell}>0$ with $\Delta_d(\ell)=d-1$ satisfying the three conditions.
From Condition (1), we have $j_0\le j_1=\ell$. Condition (2) implies
$\Delta_d(j_0)=d-1$ and Condition (3) implies
$\Delta_d(i_s)=d-1$ for $s\le u(n)$.
Therefore,
$D_0(p/q,\beta^n)$
is a constant function $d-1$ with respect to $n$, when $n$ is sufficiently large
by the explicit formula of Theorem \ref{Explicit}.

Assume
that $\beta$ satisfies (*), i.e., there exists $k$ that $\beta_k\in \C\setminus\R$ and $\beta_j<0$
for
$j\le k$, 
and the
subsequent conditions does not hold. Clearly $i_1=k$.
We show that
$(D_0(p/q,\beta^n))_{n=1,2,,\dots}$ is not eventually periodic.
Assume that $\beta_j<0$ whenever $\beta_j\in \R$. 
Then for a fix parity of $n$, two events
$$\Re(\beta_{i_1}^n)>0,$$ and 
$$\Re(\beta_{i_s}^n)<0 \text{ for } s=1,\dots,u$$ exclusively
happen infinitely often and non periodically, i.e., the set of integers $n$ corresponding to each events 
can not 
contain an infinite arithmetic progression by Lemma \ref{Indep}.
The former event contains the case $c_{i_1}(n)<0$ and $j(n)=i_1$.
The later contains the case that all $c_j(n)$ is positive
and $j(n)=d+1$. 
These two events are distinguished by the values of $\Delta_d$ and we see
$(D_0(p/q,\beta^n))_{n=1,2,\dots}$ is non periodic.

Therefore, we may assume that 
there exists $\ell\ge 2$ that $\beta_\ell>0$ and take the 
smallest index $\ell$. By assumption we see $\ell>k$.
We study the case that Condition (1), (2) or (3) does not hold.
Then a similar discussion shows that 
$$
c_j(n)>0 \text{ for } n=1,2,\dots, \ell-1\ \land\  c_{\ell}(n)<0
$$
happen infinitely often and non periodically. On the other hand
$
c_2(n)<0 
$
happen infinitely often regardless of whether $\beta_2$ is 
real or complex.
Since $\Delta_d(2)=d-1$ by Proposition \ref{PrePeriod}, 
if $\Delta_d(\ell)<d-1$
then two events are
distinguished by the values of $\Delta_d$ and we see
$(D_0(p/q,\beta^n))_{n=1,2,\dots}$ is non periodic. Thus, we may assume that 
$\Delta_d(\ell)=d-1$ and by the minimality of $\ell$, Condition
 (1) is fulfilled. Under the validity of (1), if Condition (2) 
or (3)
does not hold, then
a similar argument shows that $(D_0(p/q,\beta^n))_{n=1,2,\dots}$ is non periodic.
\end{proof}

\begin{cor}
\label{Prime}
Let $\beta$ be a Pisot number of degree $d$. If $d-1$
is a prime $\neq 3$, then $(D_0(p/q,\beta^n))_{n=1,2,\dots}$ 
is eventually periodic
if and only if $\beta$ is totally real.
\end{cor}

\begin{proof}
For $d=3$, if $\beta$ is not totally real, then
$\beta_2,\beta_3$ are complex conjugates
and there does not exist $\ell$ in the statement of
Theorem \ref{Per}. 
Thus, $(D_0(p/q,\beta^n))_{n=1,2,\dots}$ is not eventually periodic.
If $d-1\ge 4$ is a prime and $\beta$ is not totally real, we wish to show
that it is not eventually periodic. 
Since $d-1$ is a prime, $\Delta_d(j)=d-1$ if and only if $j=2$ or $j=d$.
We may assume
$\ell=d$ and $\beta_{i_1},\beta_{i_1+1}$
are complex conjugates.
By Condition (2) and (3), 
if $(D_0(p/q,\beta^n))_{n=1,2,\dots}$ 
is eventually periodic, then there must exist an index $j\neq 2,d$ 
that 
$\Delta_d(j)=d-1$, giving a contradiction.
\end{proof}
\section {Examples}

\begin{ex}
\label{Ex0}
Let $\beta>1$ be a Pisot number which is a root of $x^4-3x^3+x^2-x+1$.
We see $\beta_2,\beta_3$ are complex conjugates and $\beta_4>0$.
By taking $\ell=4$, Theorem \ref{Per} shows that
and $(D(p/q,\beta^n))_{n=1,2,\dots}$ is eventually periodic
for any $p/q\in (0,1)$.
\end{ex}

\begin{ex}
\label{Ex02}
Let $\beta>1$ be a Pisot number which is a root of $x^4-3x^3+x^2-x-1$.
We see $\beta_2,\beta_3$ are complex conjugates and $\beta_4<0$.
Since there is no positive conjugate, Theorem \ref{Per} shows that
and $(D(p/q,\beta^n))_{n=1,2,\dots}$ is not eventually periodic
for any $p/q\in (0,1)$.
\end{ex}

\begin{ex}
\label{Ex1}
Let $\beta>1$ be the totally real Pisot number which is a root
 of $x^3 - 2 x^2 - x +1$. 
Then the condition (\ref{Dom2}) is satisfied for $q=3$ and $n\ge 9$. 
The sequence $(D(1/3,\beta^n))_{n=1,2,\dots}$ 
is eventually periodic of $D_0(1/3,\beta^n)=2$ and period $26$. 
More precisely, we have $D(1/3,\beta^n)=2+D_1(1/3,\beta^n)$ with
\begin{align*}
D_1(1/3,\beta^n)= \begin{cases} 3 & n\equiv 0 \pmod{26}\\
                                6 & n\equiv 13 \pmod{26}\\
                                13 & n\equiv 0 \pmod{2} \land 13 \nmid n\\
                                26 & n\equiv 1 \pmod{2} \land 13 \nmid n
\end{cases}
\end{align*}
\end{ex}

\begin{ex}
\label{Ex2}
Let $\beta>1$ be the Pisot number defined by $x^3 - 2 x^2 - x -2$ with
complex conjugates.
Then the condition (\ref{Dom2}) is satisfied for $q=3$ and $n\ge n_0$. 
It seems we may take $n_0=21$, but it is not so easy to determine
due to the large constant $\kappa$ of Lemma \ref{Baker}.
By Corollary \ref{Prime}, the sequence $(D(1/3,\beta^n))_{n=1,2,\dots}$ 
is not eventually periodic. 
Since, $c_j(n) \pmod{3}$ is the same as Example \ref{Ex1},
$D_1(1/3,\beta^n)$ are identical and
$$
j(n)=\begin{cases} 0 & c_2(n)\ge 0\\
                  2 & c_2(n)<0
\end{cases}.
$$
Thus for $n\ge n_0$ we have
$$
D(1/3,\beta^n)=D_0(1/3,\beta^n)+\begin{cases} 3 & n\equiv 0 \pmod{26}\\
                                  6 & n\equiv 13 \pmod{26}\\
                                  13 & n\equiv 0 \pmod{2} \land 13 \nmid n\\
                                  26 & n\equiv 1 \pmod{2} \land 13 \nmid n
\end{cases}
$$
where
$$
D_0(1/3,\beta^n)=\begin{cases} 2 & \text{ if } \Re(\beta_2^n)\ge 0\\
0 & \text{ if } \Re(\beta_2^n)<0
\end{cases}.
$$
\end{ex}

\begin{ex}
Let $\beta>1$ be the Pisot number defined by $x^5-5 x^4+4 x^3-1$ that
$\beta_2,\beta_3$ and
$\beta_4,\beta_5$ are pairs of complex conjugates. We have 
 $x^5-5x^4+4x^3-1\equiv (x^2+x+1)(x^3+x+1) \mod 2$ and 
the multiplicative order of $A(1) \pmod{2}$ is $(2^2-1)(2^3-1)=21$.
Then there exist $n_0\ge 27$ that
$$
D_0(1/2,\beta^n)= \begin{cases} 4& \Re(\beta_2^n)\ge 0\\
               3& \Re(\beta_4^n)\ge 0\ \land\ \Re(\beta_2^n)<0\\
                0& \text{otherwise}
  \end{cases}
$$
and
$$
D_1(1/2,\beta^n)=
\begin{cases} 8 & 21\mid n\\
              14 & 3\mid n\ \land\ 21\nmid n\\
              12 & 7\mid n\ \land\ 21\nmid n\\
              21 & \text{otherwise}
\end{cases}
$$
for $n\ge n_0$.
\end{ex}


\bigskip

{\bf Appendix 1.}
\bigskip

We show the equality that appeared in the 1-st part of the proof of Theorem \ref{Main2}:
the cardinality of 
$$
\left.\left\{ (x_1,x_2,\dots,x_d)\in \{0,1,\dots, q-1\}^d \ \right|\ 
\begin{array}{l}\mathrm{GCD}(x_1,x_2,\dots, x_d,q)=1\\ 
x_d \equiv 0 \pmod{r}
\end{array}
\right\}
$$
is equal to
$$
\frac{q^d}{r} \prod_{\ell\mid q} \left(1-\frac {GCD(r,\ell)}{\ell^d}\right).
$$

\begin{proof}
This belongs to elementary number theory, see \cite{Apostol76}.
Let $\mu$ be the M\"obius function. 
The cardinality is
\begin{align*}
&\sum_{x_1=0}^{q-1} \dots \sum_{x_d=0}^{q-1} \sum_{\begin{array}{l}v \mid x_i\ (i=1,2,\dots, d)\\
v \mid q, \ r \mid x_d \end{array}} \mu(v)\\
&=\sum_{v \mid q} \left(\sum_{x_1=0}^{q-1} \sum_{v\mid x_1}\right)\dots
\left(\sum_{x_{d-1}=0}^{q-1} \sum_{v\mid x_{d-1}}\right)
\left(\sum_{x_{d}=0}^{q-1} \sum_{v\mid x_{d},\ r \mid x_d}\right) \mu(v)\\
&=\sum_{v \mid q} \left(\frac qv\right)^{d-1} \frac q{LCM(v,r)} \mu(v)\\
&=\frac {q^d}r \sum_{v\mid q} \frac {GCD(v,r) \mu(v)}{v^d}.
\end{align*}
Since $v\mapsto GCD(v,r)/v^d$ is multiplicative, we obtain the product form.

\end{proof}
\bigskip

{\bf Appendix 2.}
\bigskip

We detail the final part of the proof of Therem \ref{Main2}.
Assume that $(\tilde{t}_m)=\frac 1q(t_m)+(\delta_{m})$ has a preperiod $M>0$ and a
period $\gamma$. 
Using formal power series
as in the proof of Theorem \ref{Main}, we have
$$
\left(
\sum_{m=0}^{M-1} \tilde{t}_m x^m +\frac{\sum_{m=M}^{M+\gamma-1} \tilde{t}_m x^m}{1-x^{\gamma}}\right)
\left(\sum_{i=0}^d c_{i}(n)x^{i}\right)
=P(x)+
\frac{Q(x)}{1-x^\gamma}
$$  
with $\deg Q<\gamma$ and $\tilde{t}_{M-1}\neq \tilde{t}_{M-1+\gamma}$. Since
the coefficient of $x^{M-1+\gamma}$ of
$$
(1-x^{\gamma})\sum_{m=0}^{M-1} \tilde{t}_m x^m +\sum_{m=M}^{M+\gamma-1} \tilde{t}_m x^m
$$
is non-zero, we have $\deg P= M+d$. Therefore the preperiod is $M+d$ and the period is $\gamma$ 
and the total period of $\Xi$ is $M+d+\gamma$. This is obtained
by adding $d$ to the total period of $(\tilde{t}_m)$. 
When $M=0$, i.e., $(\tilde{t}_m)$ is purely periodic, the preperiod is not greater than 
$M+d$ but it could be less as in the proof of Proposition~\ref{PrePeriod}.
\end{proof}

\end{document}